\documentclass[]{interact}
\usepackage{latexsym}
\usepackage{anyfontsize} 
\usepackage{tikz} 
\usetikzlibrary{cd} 
\usepackage{color}
\usepackage{hyperref}
\usepackage{url}
\usepackage{breakurl}
\newcommand{\bburl}[1]{\textcolor{blue}{\url{#1}}}

\makeatletter
\newcommand{\monthyear}[1]{%
  \def\@monthyear{\uppercase{#1}}}
\newcommand{\volnumber}[1]{%
  \def\@volnumber{\uppercase{#1}}}
\makeatother

\newcommand{\Q}{{\mathbb Q}}

\newcommand{\Z}{{\mathbb Z}}

\theoremstyle{plain}
\numberwithin{equation}{section} 
\newtheorem{thm}{Theorem}[section] 
\newtheorem{theorem}[thm]{Theorem}
\newtheorem{lemma}[thm]{Lemma}
\newtheorem{example}[thm]{Example}
\newtheorem{definition}[thm]{Definition}

\newtheorem{corollary}[thm]{Corollary}

\numberwithin{table}{section} 
\numberwithin{figure}{section}

\DeclareMathOperator{\lcm}{lcm}

\begin{document}

\monthyear{Month Year}
\volnumber{Volume, Number}
\setcounter{page}{1}

\title{Cyclic Fibonacci sequences}
\author{
\name{Khubilai Brown\textsuperscript{a}, Vivaan Daxini\textsuperscript{b}, Benjamin Goldlust\textsuperscript{c}, Mohammad Javaheri\textsuperscript{d}, Nazlee Khalili\textsuperscript{e}, Steven J. Miller\textsuperscript{f}, Vishal Muthuvel\textsuperscript{g}, Yunxi Zhang\textsuperscript{h}}
\thanks{Email addresses: khubilaibrown@gmail.com, vivdax54@gmail.com, bgoldlu2@uoregon.edu, mjavaheri@siena.edu, nakh2024@mymail.pomona.edu, sjm1@williams.edu, mvishal@mit.edu, shellyxzhang@g.ucla.edu}
\affil{\textsuperscript{a}Department of Mathematics, Western Washington University, Bellingham, WA USA; \\\textsuperscript{b}Archbishop Mitty High School, San Jose, CA USA; \\
    \textsuperscript{c}Department of Mathematics, University of Oregon, Eugene, OR USA;\\
    \textsuperscript{d}Department of Mathematics and Statistics, Siena University, Loudonville, NY USA;\\
	\textsuperscript{e}Pomona College, Claremont, CA USA;\\
    \textsuperscript{f}Department of Mathematics and Statistics, Williams College, Williamstown, MA USA;\\
    \textsuperscript{g}Department of Mathematics, Massachusetts Institute of Technology, Cambridge, MA USA;
	\textsuperscript{h}Department of Mathematics, University of California, Los Angeles, CA USA}}

\date{}

\maketitle

\bigskip

\begin{abstract}
	A cyclic Fibonacci sequence modulo $n$ is a Fibonacci sequence $f_0,f_1,\dots$ satisfying the recursion $f_{i+1}=f_{i-1}+f_i$ such that $f_i\equiv f_j \pmod{n} \Rightarrow f_{i+1} \equiv f_{j+1} \pmod{n}$ for all $i,j\geq 0$. We prove that if $p \equiv \pm 1 \pmod{5}$ for every prime factor $p$ of $n$, then a coprime cyclic Fibonacci sequence modulo $n$ exists. In addition, we study cyclic Fibonacci sequences in finite groups. In particular, we prove that, among non-cyclic abelian finite groups, only $\mathbb{Z}_2 \times \mathbb{Z}_2$ and $\mathbb{Z}_3 \times \mathbb{Z}_3$ admit a Fibonacci sequence that precisely includes the non-identity elements. 
\end{abstract}



\section{Introduction}

Given integers $f_0$ and $f_1$, define the associated {\it Fibonacci} sequence $\{f_i\}_{i \geq 0}$ by the recurrence 
$$f_{i+1} \ = \ f_{i-1}+f_i, \quad i\geq 1.$$
The Fibonacci sequence $\{F_i\}_{i \geq 0}$ associated with $0$ and $1$ is called the {\it standard} Fibonacci sequence; to be explicit, it is defined by 
$$F_0 = 0, \quad F_1 = 1, \quad F_{i+1}=F_i+F_{i-1} \text{ for all } i \geq 1.$$ 
We also set $F_{-1}=1$ so that the recursion also holds for $i=0$.
Every Fibonacci sequence satisfies
\begin{equation}\label{fibeq}
    f_i \ = \ F_if_1+F_{i-1}f_0, \quad i\geq 0.
\end{equation}

For a positive integer $n$ and a Fibonacci sequence $\{f_i\}_{i \geq 0}$, we define a {\it period} of $\{f_i\}_{i \geq 0}$ modulo $n$ as a positive integer $k$ such that $$f_{i} \ \equiv \ f_{i+k} \pmod{n} \quad  \text{ for all } i \geq 0;$$ the smallest such $k$ is called the {\it least period}. Furthermore, we define the {\it repeating block} of $\{f_i\}_{i \geq 0}$ modulo $n$ as the list of the first $k$ terms of the sequence:
$$f_0, \dots, f_{k-1},$$
where $k$ is the period. In the case of the standard Fibonacci sequence, the period modulo $n$ is called the {\it Pisano} period and is denoted $\pi(n)$. Equation \eqref{fibeq} implies that the period of any Fibonacci sequence modulo $n$ actually divides $\pi(n)$. 

\begin{definition}
Let $f_0,f_1,\dots$ be a Fibonacci sequence of integers and $n$ be a positive integer. 
\begin{itemize}
    \item[i)] The sequence is called `cyclic' ({\it CF-sequence}) modulo $n$ if there are no repeated terms in its repeating block, or equivalently, for all $i,j \geq 0$:
$$f_i \ \equiv \ f_j \pmod{n} \quad \Longrightarrow\quad f_{i+1} \ \equiv \ f_{j+1} \pmod n.$$ 
The period of a CF-sequence is also referred to as its length.   
\item[ii)] The sequence is called `coprime' modulo $n$ if $\gcd(f_i,n)=1$ for all $i\geq 0$. 
\item[iii)] The sequence is called `complete' modulo $n$ if its terms contain every congruence class modulo $n$.
\item[iv)] The sequence is called `reduced' modulo $n$ if its terms contain all the nonzero congruence classes modulo $n$.
\end{itemize}
\end{definition}

\begin{example}
The Fibonacci sequence $1,8, \dots$ modulo $11$ has repeating block
$$1,8,9,6,4,10,3,2,5,7,$$
which contains every nonzero residue modulo $11$ exactly once. Hence it is a reduced and coprime cyclic Fibonacci sequence. By contrast, the Fibonacci sequence $1,6,7, \dots$ modulo $29$ has repeating block
$$1, 6, 7, 13, 20, 4, 24, 28, 23, 22, 16, 9, 25, 5,$$
whose terms are all distinct and relatively prime to $29$ but do not exhaust the nonzero residue classes. Thus it is coprime and cyclic but not reduced. 
\end{example}

Brison \cite{Brison} determined all prime moduli for which a reduced CF-sequence exists. He used the term {\it complete $\Phi$-sequence} and studied such sequences in the context of finite fields. 

\begin{theorem}[Brison \cite{Brison}, 1992]\label{Brison}
There exists a reduced CF-sequence modulo a prime $p$ if and only if $p=5$ or $\pi(p)=p-1$. 
\end{theorem}

The Fibonacci roots modulo an integer $n$ are the roots of $x^2-x-1$ modulo $n$. If $x$ is a Fibonacci root, then the geometric sequence $1,x,x^2, \dots$ is a coprime CF-sequence modulo $n$. Consequently, if every prime divisor $p$ of an integer $n$ satisfies
$$p \ \equiv \ \pm 1 \pmod{5},$$ 
then coprime CF-sequences exist modulo $n$ (Theorem \ref{nazlee1}). The converse, however, is false. For example, the Fibonacci sequence $1,7,8,\dots$ is a coprime CF-sequence modulo $377=13\times 29$, even though $13 \not \equiv \pm 1 \pmod{5}$.

The discussion thus far extends naturally to the setting of finite groups. A sequence of elements $g_0,g_1, g_2, \dots$ in a group $G$ is called a Fibonacci sequence if \[g_{n+1} \ = \ g_{n-1} g_n,\] 
for all $n\geq 1$. Knox \cite{Knox} observed that for every Fibonacci sequence $\{g_n\}_{n \geq 0}$ in a finite group $G$, there exists a positive integer $k$ such that $g_{i+k}=g_i$ for all $i\geq 0$. As before, the smallest such positive integer $k$ is called the {\it period} of the sequence and $g_0, g_1, \dots, g_{k-1}$ is called the {\it repeating block} thereof.

\begin{definition}
    Let $g_0, g_1, \dots $ be a Fibonacci sequence in $G$. 
    \begin{itemize}
        \item[i)] The sequence is called `cyclic' (or CF-sequence) if there are no repeated terms in its repeating block, or equivalently, for all $i,j \geq 0$:
        \[g_i \ = \ g_{j} \quad \Longrightarrow\quad g_{i+1} \ = \ g_{j+1}. \] 
        The period of a CF-sequence is sometimes referred to as the length. 
        \item[ii)] The sequence is called `coprime' if it is not included entirely in a proper subgroup of $G$. For $G=\mathbb{Z}_n$ this notion is weaker than Definition~1.1(ii): it only requires
$\gcd(g_0,g_1,n)=1$; for instance $0,1,1,2,\dots$ is coprime in this sense.
        \item[iii)] The sequence is called `complete' if it contains every element of the group. 
\item[iv)] The sequence is called `reduced' if it contains precisely the non-identity elements. 
    \end{itemize}
\end{definition}

Knox \cite{Knox} showed that a Fibonacci sequence containing the identity is included in a cyclic subgroup. This together with Burr's result \cite{Burr} on complete Fibonacci sequences modulo integers implies the following theorem.

\begin{theorem}[Burr-Knox \cite{Burr,Knox}]\label{knoxburr}
    The only finite groups that admit a complete Fibonacci sequence are the cyclic groups of order $n=5^km$, where $k\geq 0$ and
$$m \in \{1,2,4,6,7,14\} \cup \{3^j : j \geq 0\}.$$
\end{theorem}

Brison \cite{Brison} proved that if $p\geq 7$, the additive group $(\mathbb{Z}_p)^k$ admits a reduced CF-sequence if and only if $k=1$ and $\pi(p)=p-1$. In Theorem \ref{khubilai2}, we show that the only non-cyclic abelian groups admitting a reduced Fibonacci sequence are $\Z_2 \times \Z_2$ and $\Z_3 \times \Z_3$.

While every finite non-cyclic abelian group admits a CF-sequence (Theorem \ref{allabel}), we give infinitely many examples of non-cyclic abelian groups that do not admit coprime CF-sequences (Example \ref{2k}). 

Building on these results, our main contributions in this article can be summarized as follows. 

\subsection*{Summary of results}

\begin{itemize}
    \item Every coprime CF-sequence modulo a prime $p$ with length $\pi(p)$ is a coprime CF-sequence modulo $p^k$ with length $\pi(p^k)$ for all $k\geq 1$ (Theorem \ref{ben2}).
    \item If every prime factor $p$ of an integer $n$ satisfies $p \equiv \pm 1 \pmod{5}$, then there exist at least $2^m$ coprime CF-sequences modulo $n$, where $m$ is the number of distinct prime factors of $n$ (Theorem \ref{nazlee1}).
    \item The natural density of integers modulo which a coprime CF-sequence exists is zero assuming the Generalized Riemann Hypothesis (Theorem \ref{viv no sequence density}). 
    \item Modulo an integer $n$ there are at most two possible lengths for coprime Fibonacci sequences (Theorem \ref{mainlengths}). 
    \item Every finite non-cyclic abelian group admits a non-constant cyclic Fibonacci sequence (Theorem \ref{allabel}). 
    \item The only finite non-cyclic abelian groups that admit a reduced Fibonacci sequence are $\mathbb{Z}_2 \times \mathbb{Z}_2$ and $\mathbb{Z}_3 \times \mathbb{Z}_3$ (Theorem \ref{khubilai2}). 
\end{itemize}
Section \ref{phisection1} is dedicated to CF-sequences modulo integers. In Section \ref{nocoprime}, we show that the natural density of integers modulo which a coprime CF-sequence exists is zero assuming the Generalized Riemann Hypothesis (Theorem \ref{viv no sequence density}). In Section \ref{philength}, we study the period lengths of Fibonacci sequences modulo integers. In Section \ref{groups}, we discuss Fibonacci sequences in finite groups in more detail especially in the abelian case. Finally, in Section \ref{openproblems}, we propose several open problems on CF-sequences.

\section{Coprime CF-sequences Modulo Integers}\label{phisection1}

For what values of $n$ does there exist at least one coprime CF-sequence modulo $n$ and how  many {\it non-equivalent} coprime CF-sequences exist? 
\begin{definition}
Two integer sequences $f_0,f_1,\dots$ and $g_0,g_1,\dots$ are called equivalent modulo $n$ if each sequence is an integer multiple of the other sequence modulo $n$; more precisely, if there exist integers $x,y$ such that $f_i \equiv xg_i \pmod{n}$ and $g_i \equiv yf_i \pmod{n}$ for all $i\geq 0$.

We denote the number of non-equivalent coprime CF-sequences modulo $n$ by $\mu(n)$.
\end{definition}

Let $\operatorname{ord}_n(a)$ denote the multiplicative order of $a$ modulo $n$, that is, the least positive integer $k$ such that $a^k \equiv 1 \pmod{n}$. The following lemma describes the relationship between the multiplicative orders of Fibonacci roots and the Pisano period. 

\begin{lemma}\label{ordalpha}
Let $p$ be a prime number such that $p \equiv \pm 1 \pmod{5}$, and let $\alpha, \beta$ be the roots of $x^2-x-1$ modulo $p$. Then $\operatorname{ord}_p(\alpha)$ and $\operatorname{ord}_p(\beta)$ are not both odd. Let $\alpha$ be such that $\operatorname{ord}_p(\alpha)$ is even. Then for each $k\geq 1$ there exist $\alpha_k, \beta_k \in \mathbb{Z}_{p^k}$ such that $\alpha_k, \beta_k$ satisfy the equation $x^2-x-1\equiv 0$ modulo $p^k$, $\alpha_1=\alpha$, $ \beta_1=\beta$, and 
\begin{itemize}
    \item[i)]  $\alpha_{k+1} \equiv \alpha_{k} \pmod{p^{k}}$ and $\beta_{k+1} \equiv \beta_{k} \pmod{p^{k}}$,
    \item[ii)]if $\operatorname{ord}_p(\beta)$ is odd, then $\pi(p^k)=\operatorname{ord}_{p^k} (\alpha_k)=2\operatorname{ord}_{p^k}(\beta_k)\equiv 2 \pmod{4}$, and
    \item[iii)]if $\operatorname{ord}_p(\beta)$ is also even, then $\pi(p^k)=\operatorname{ord}_{p^k}(\alpha_k)=\operatorname{ord}_{p^k}( \beta_k) \equiv 0 \pmod{4}$.
\end{itemize}
\end{lemma}

\begin{proof}
The case $k=1$ follows from Theorem 2.5 of \cite{Brison}, and the general case follows from Lemmas 2.4 and 2.5 of \cite{li2}. For the reader's convenience, we sketch the argument. Since $f(x)=x^2-x-1$ has
$f'(\alpha)^2=(2\alpha-1)^2=5\not\equiv 0\pmod p$, Hensel's lemma lifts $\alpha,\beta$
uniquely to roots $\alpha_k,\beta_k$ modulo $p^k$, compatibly in $k$, which gives (i);
moreover $\alpha_k\beta_k=-1$. Binet's formula
$F_n\equiv(\alpha_k^n-\beta_k^n)/(\alpha_k-\beta_k)\pmod{p^k}$, in which
$\alpha_k-\beta_k$ is a unit, gives
$\pi(p^k)=\operatorname{lcm}(\operatorname{ord}_{p^k}\alpha_k,\operatorname{ord}_{p^k}\beta_k)$.
Finally $\beta_k=-\alpha_k^{-1}$. If $\operatorname{ord}\beta_k$ is odd, then
$\operatorname{ord}\alpha_k=2\operatorname{ord}\beta_k\equiv2\pmod4$. If both orders are
even, they are equal ($(\Z/p)^\times$ is cyclic, so $-1$ is its unique element of order $2$), say to $m$, and $4\mid m$: otherwise $\alpha_k^{m/2}=-1$ would give
$\beta_k=\alpha_k^{m/2-1}$, which has odd order.
\end{proof}

If $f_0,f_1,\dots$ is a Fibonacci sequence with period $d$ modulo $n$, then $d \mid \pi(n)$. Hence the largest possible length of a CF-sequence modulo $n$ is $\pi(n)$. 

\begin{definition}
    A maximal CF-sequence $f_0,f_1,\dots$ modulo $n$ is a CF-sequence that has length $\pi(n)$. We denote the number of non-equivalent maximal coprime CF-sequences modulo $n$ by $\mu_0(n)$. 
\end{definition}

We denote the $p$-adic valuation of an integer $n$ by $\nu_p(n)$, that is the largest integer $k$ such that $p^k \mid n$. Also, let $z(p)$ denote the rank of apparition modulo $p$, that is the least positive integer such that $p \mid F_{z(p)}$. If $z(p) \mid i$ and $p \neq 2, 5$, then \cite{Lengyel}
\begin{equation}\label{leng}
    \nu_p(F_i) \ = \ \nu_p(i)+\nu_p(F_{z(p)}).
\end{equation}

\begin{lemma}\label{ppowers}
    Let $p \neq 2, 5$ be a prime and $t=t(p)$ be the largest integer such that $\pi(p^t)=\pi(p)$. Then
    \begin{equation}\label{pipower}
    \pi(p^i)=\begin{cases}
        \pi(p) & \mbox{if $1\leq i \leq t(p)$};\\
        p^{i-t(p)}\pi(p) & \mbox{if $i>t(p)$},
    \end{cases} 
    \end{equation}
    and 
    \begin{equation}\label{zpower}
    z(p^i)=\begin{cases}
        z(p) & \mbox{if $1\leq i \leq t(p)$};\\
        p^{i-t(p)}z(p) & \mbox{if $i>t(p)$}.
    \end{cases} 
    \end{equation}
    In addition, $t(p)=\nu_p(F_{z(p)})$.
\end{lemma}

\begin{proof}
    Equations \eqref{pipower} and \eqref{zpower} follow from \cite{R,Wall}. The idea is as follows. Put $e=\nu_p(F_{z(p)})$. By \eqref{leng}, $p^i\mid F_n$ if and only if
$z(p)\mid n$ and $\nu_p(n)\ge i-e$; this is \eqref{zpower} with $t=e$. Next,
$Q^{z(m)}\equiv F_{z(m)+1}I\pmod m$ for $Q=\left(\begin{smallmatrix}1&1\\1&0\end{smallmatrix}\right)$,
so $\pi(m)=z(m)\operatorname{ord}_m(F_{z(m)+1})$, and this order divides $4$. The
$4$th roots of unity modulo $p^i$ reduce injectively modulo $p$, so
$\pi(p^i)/z(p^i)=\pi(p)/z(p)$, which gives \eqref{pipower} with the same $t$.

To prove $t=\nu_p(F_{z(p)})$, we note that since $z(p^{t+1})>z(p^t)$, we have $t\leq \nu_p(F_{z(p^t)})<t+1$, and so $t= \nu_p(F_{z(p^t)})=\nu_p(F_{z(p)})$. Note that $p\nmid\pi(p)$ for $p\ne 5$, since $\pi(p)$ divides $p-1$ or $2(p+1)$.
\end{proof}

The next lemma shows how increasing the Fibonacci index by a multiple of $\pi(n)$ modifies the term modulo $p^k$, where $n=p^{k-1}$ and $p$ is an odd prime.

\begin{lemma}\label{fibid}
Let $p$ be an odd prime and $n=p^{k-1}$, $k> t$, where $t=t(p)=\nu_p(F_{z(p)})$ is the largest integer with $\pi(p^t)=\pi(p)$. Then for all $r\ge 0$ and $j\ge -1$:
\begin{equation}\label{mainr}
    F_{r\pi(n)+j} \ \equiv \ F_j+arp^{k-1}L_j \pmod{p^{k}},
\end{equation}
    where $a\not\equiv 0 \pmod p$ is a constant depending only on $p$ and $k$, and $L_i,i\geq 0$, is the standard Lucas sequence defined by $L_{-1} = -1$, $L_0=2$, $L_1=1$, and $L_{i+1}=L_{i-1}+L_i$, $i\geq 0$.
\end{lemma}

\begin{proof}
    Since $F_{\pi(n)} \equiv 0 \pmod{p^{k-1}}$, there exists an integer $a$ such that $F_{\pi(n)} \equiv 2ap^{k-1} \pmod{p^k}$. Since $k > t$, by Lemma \ref{ppowers}, we have $\pi(p^{k-1})=p^{k-1-t}\pi(p)$. If $p\neq 5$, then 
    $$\nu_p(F_{\pi(n)}) \ = \ \nu_p(\pi(n))+\nu_p(F_{z(p)}) \ = \ k-1-t+\nu_p(F_{z(p)}) \ = \ k-1.$$
    If $p=5$, then $\pi(n)=\pi(5^{k-1})=4 \times 5^{k-1}$, hence \cite[Lemma 1]{Lengyel}
    $$\nu_p(F_{\pi(n)}) \ = \ \nu_p(\pi(n)) \ = \ k-1.$$
    Therefore, for all odd primes $p$, we have $p \nmid a$. 
    
  Next, we deal with the base cases $j=0,1$.

    First, suppose that $j=0$. We prove the claim in this case by induction on $r\geq 0$. The base case follows from our choice of $a$. For the induction step, we note that
    \begin{align*}
        F_{(r+1)\pi(n)} & \ \equiv \ F_{\pi(n)+1}F_{r\pi(n)}+F_{\pi(n)}F_{r\pi(n)-1}  \\
        & \ \equiv \ F_{r \pi(n)}+F_{\pi(n)}  \\
        &  \ \equiv \ 2arp^{k-1}+2ap^{k-1} 
        \\
        & \ \equiv \ 2a(r+1)p^{k-1} &  \pmod{p^k}.
    \end{align*}

Next, suppose that $j=1$. We prove the claim in this case by induction on $r\geq 0$. For $r=0$, we need to show that $F_{\pi(n)+1} \equiv 1+ap^{k-1} \pmod{p^k}$. It follows from the equations
\begin{align}\label{eqF1}
F_{\pi(n)+1}(2-F_{\pi(n)+1}) & =1-(F_{\pi(n)+1}-1)^2 \equiv 1 \pmod{p^{k}},\\
F_{\pi(n)+1} F_{\pi(n)-1} & =F_{\pi(n)}^2+(-1)^{\pi(n)}\equiv 1 \pmod{p^{k}},
\end{align}
that $F_{\pi(n)-1}\equiv 2-F_{\pi(n)+1} \pmod{p^{k}}$, or equivalently, 
$$2(F_{\pi(n)+1}-1) =F_{\pi(n)+1}+F_{\pi(n)}+F_{\pi(n)-1}-2 \equiv F_{\pi(n)}\equiv 2ap^{k-1} \pmod{p^k},$$
which implies that $F_{\pi(n)+1} \equiv 1+ap^{k-1} \pmod{p^k}$. This establishes the base case of the induction. The inductive step follows from 
\begin{align*}
        F_{(r+1)\pi(n)+1} & \ \equiv \ F_{\pi(n)+1}F_{r\pi(n)+1}+F_{\pi(n)}F_{r\pi(n)}  \\
        & \ \equiv \ (1+ap^{k-1})(1+arp^{k-1})  \\
        &  \ \equiv \ 1+a(r+1)p^{k-1} & \pmod{p^k}.
    \end{align*}

    Now that we have established \eqref{mainr} for $j=0,1$, we prove the general case by induction on $j\geq 0$. Suppose the claim is true for all integers less than $j$. Then
\begin{align*}
    F_{r\pi(n)+j} & \equiv F_{r\pi(n)+j-2} + F_{r\pi(n)+j-1} \\
    & \equiv (F_{j-2}+arp^{k-1}L_{j-2})+(F_{j-1}+arp^{k-1}L_{j-1}) \\
    & \equiv F_j+arp^{k-1}L_j & \pmod{p^k}.
\end{align*}
Finally, \eqref{mainr} also holds for $j=-1$: using $F_{-1}=1$ and $L_{-1}=-1$,
$F_{r\pi(n)-1}=F_{r\pi(n)+1}-F_{r\pi(n)}\equiv 1+arp^{k-1}-2arp^{k-1}=F_{-1}+arp^{k-1}L_{-1}\pmod{p^k}$.
The induction step is completed and the lemma follows.
\end{proof}

By Lemma \ref{ordalpha}, $\mu_0(p^k) \geq 1$ for all primes $p \equiv \pm 1 \pmod{5}$ and $k\geq 1$. The following theorem gives a better lower bound. 

\begin{theorem}\label{ben2}
Let $p$ be a prime number and let $k\geq 1$. Then every maximal coprime CF-sequence modulo $p$ is a maximal coprime CF-sequence modulo $p^k$. In particular, 
$$\mu_0(p^k) \geq p^{k-1}\mu_0(p),$$
i.e., each admissible $y \mod p$ has $p^{k-1}$ lifts, each of which qualifies.
\end{theorem}

\begin{proof}
Since for $p=2,5$, there are no maximal coprime CF-sequences, we can assume that $p\neq 2, 5$. Let $t$ be the largest integer such that $\pi(p^t)=\pi(p)$. Then $\pi(p^k)=p^{k-t}\pi(p)$ for all $k\geq t$ by Lemma \ref{ppowers}. 

Multiplying a sequence by a unit preserves the properties of being cyclic, coprime and maximal, both modulo $p$ and modulo $p^k$. Since $f_0$ is a unit, we may therefore assume
$f_0=1$. Let $f_0=1,f_1,\dots$ be a sequence of integers that forms a coprime CF-sequence modulo $p$. We prove by induction on $k\geq 1$ that it also forms a coprime CF-sequence modulo $p^k$ of length $\pi(p^k)$. The base case is clear. To prove the induction step, suppose $f_i,i\geq 0$, is a coprime CF-sequence modulo $p^{k-1}$ of length $\pi(p^{k-1})$. 

Suppose that $f_i\equiv f_j\pmod{p^k}$ for some $i>j\ge0$. We need to show that
$\pi(p^k)\mid(i-j)$. Every Fibonacci sequence modulo $p^k$ is periodic with period
dividing $\pi(p^k)$. So replacing $(i,j)$ by $(i+\pi(p^k),\,j+\pi(p^k))$ changes neither
the hypothesis $f_i\equiv f_j\pmod{p^k}$ nor the conclusion, and we may assume $j\ge1$.
By \eqref{fibeq} (with $f_0=1$), the hypothesis reads
$F_if_1+F_{i-1}\equiv F_jf_1+F_{j-1}\pmod{p^k}$. From $f_i \equiv f_j \pmod{p^{k-1}}$ and the induction hypothesis, we have $\pi(n) \mid (i-j)$, where $n=p^{k-1}$. If $k\leq t$, then $\pi(p^k)=\pi(p^{k-1})=\pi(p)$, which implies that $\pi(p^k) \mid (i-j)$ and the claim follows. Thus suppose that $k>t$.

Since $\pi(n) \mid (i-j)$ and $i>j$, there exists an integer $r\geq 1$ such that $i=r\pi(n)+j$. Since $\pi(p^k)= p \pi(p^{k-1})$ for $k>t$, we need to show that $r \equiv 0 \pmod{p}$. For the sake of contradiction, suppose $p \nmid r$. It follows from Lemma \ref{fibid} that 
\begin{align}
    F_i & \ \equiv \ F_j \ + \ arp^{k-1}L_j \pmod{p^k},\\
    F_{i-1} & \ \equiv \ F_{j-1} \ + \ arp^{k-1}L_{j-1} \pmod{p^k},
\end{align}
where $a$ is a constant depending only on $p$ and $k$ and $p \nmid a$. 
These together with $F_if_1+F_{i-1} \equiv F_jf_1+F_{j-1} \pmod{p^k}$ imply that
$$arp^{k-1}( f_1L_j +L_{j-1}) \ \equiv \ 0 \pmod{p^{k}},$$
or, equivalently, $f_1L_j+L_{j-1}\equiv0\pmod p$. Since $L_\ell=F_\ell+2F_{\ell-1}$ for all
$\ell\ge0$ (recall $F_{-1}=1$), applying this with $\ell=j$ and $\ell=j-1\ge0$ gives
\[
  f_j+2f_{j-1}\equiv f_1(F_j+2F_{j-1})+(F_{j-1}+2F_{j-2})=f_1L_j+L_{j-1}\equiv0\pmod p.
\]
Let $y=f_{j-1}$, then $f_j \equiv -2y \pmod p$ and $f_{j+1} \equiv -y \pmod p$. By induction on $s\geq 0$: 
$$f_{j+s} \ \equiv \ -yL_{s} \pmod{p}.$$
Since $L_{\pi(p)-\ell}\equiv(-1)^\ell L_\ell\pmod p$ for $0\le\ell\le\pi(p)$, taking $\ell=2$
gives 
$$f_{j+\pi(p)-2} \ \equiv \ -yL_{\pi(p)-2} \ \equiv \ -yL_2 \ \equiv \ f_{j+2} \pmod{p},$$
where $y\not\equiv 0\pmod p$ by coprimality, and $\pi(p)>4$, so the indices $j+2$ and
$j+\pi(p)-2$ are distinct modulo $\pi(p)$. This contradicts that $f_i,i\geq 0$, is cyclic modulo $p$ of length $\pi(p)$. Thus $r \equiv 0 \pmod p$, and the theorem follows. 
\end{proof}

It is worth mentioning that the maximality condition in Theorem \ref{ben2} is needed, since for example the Fibonacci sequence $1,4, \dots$ is a CF-sequence modulo $11$ but not modulo $121$.

A prime $p$ is called a \emph{Wall--Sun--Sun prime} if $p^2\mid F_{\pi(p)}$, or equivalently $\pi(p^2)=\pi(p)$, i.e.\ $t(p)\ge 2$. No Wall--Sun--Sun prime is known. The converse of Theorem 2.6 is true if $p$ is not a Wall--Sun--Sun prime, i.e.\ if $t(p)=1$. In this regard, Theorem \ref{ben2} can be strengthened as follows.

\begin{theorem}\label{bencon}
Let $p$ be a prime that is not a Wall--Sun--Sun
prime, and let $k\ge 1$. Then a Fibonacci sequence is a maximal coprime CF-sequence modulo $p$ if and only if it is a maximal coprime CF-sequence modulo $p^k$. In particular,
\begin{equation}\label{mu0equal}
    \mu_0(p^k)=p^{k-1}\mu_0(p).
\end{equation}
\end{theorem}

\begin{proof}
\emph{The primes $2$ and $5$.} Every Fibonacci sequence modulo $2$ contains
an even term, so there are no coprime sequences modulo $2^k$. For $p=5$, a coprime CF-sequence modulo $5^k$ has $\pi(5^k)=4\times 5^k$ pairwise distinct terms if it
is maximal, all relatively prime with $5$; but there are only $\varphi(5^k)=4\times 5^{k-1}$ congruence classes modulo $5^k$ that are relatively prime with $5$. Henceforth $p\ne 2,5$.

The case $k=1$ is trivial, and the implication
``mod $p$ $\Rightarrow$ mod $p^k$'' is Theorem~\ref{ben2}. It remains to
prove the converse for $k\geq 2$.

Let $f_0=1,f_1=y,\dots$ be a maximal coprime CF-sequence modulo $p^k$, and set
\[
L=\pi(p^k)=p^{k-1}\pi(p).
\]
The terms
$f_0,\dots,f_{L-1}$ are pairwise incongruent modulo $p^k$.

Reduce the sequence modulo $p$. Since $p\nmid f_i$ for all $i$, it is a
coprime Fibonacci sequence modulo $p$ with $f_0=1$. Let $d$ be its least
period modulo $p$. Then $d\mid \pi(p)$, and $d\mid L$ because $L$ is a period
modulo $p^k$, hence modulo $p$.

Fix a residue $r$ modulo $p$ that occurs in the sequence, and let $m_r\ge1$
be the number of indices $0\le i<d$ with $f_i\equiv r \pmod p$. Among
$f_0,\dots,f_{L-1}$, which consist of $L/d$ full periods modulo $p$, the class
$r$ occurs exactly $(L/d)\,m_r$ times. These terms are pairwise incongruent
modulo $p^k$, and exactly $p^{k-1}$ residues modulo $p^k$ reduce to $r$.
Therefore
\[
\frac{L}{d}\,m_r\le p^{k-1}
\quad\Longleftrightarrow\quad
\frac{\pi(p)}{d}\,m_r\le 1 .
\]
As $d\mid\pi(p)$ and $m_r\ge 1$, this forces $d=\pi(p)$ and $m_r=1$. In
particular $f_0,\dots,f_{\pi(p)-1}$ are pairwise incongruent modulo $p$, so the sequence is a CF-sequence modulo $p$ of length
$\pi(p)$. It is coprime, hence a maximal coprime CF-sequence modulo $p$.

To prove \eqref{mu0equal}, let $\Lambda_0(n)$ denote the set of integers $y$ modulo $n$ such that the Fibonacci sequence $1,y,\dots$ is a maximal coprime CF-sequence modulo $n$. One has $\mu_0(n)=|\Lambda_0(n)|$ since a sequence with $f_0 = 1$ is equivalent to no other sequences with $f_0 = 1$. Let $\rho:\mathbb{Z}_{p^k}\to\mathbb{Z}_p$ be the reduction modulo $p$. We have shown so far that $\Lambda_0(p^k)=\rho^{-1}(\Lambda_0(p))$. Every set $\rho^{-1}(i)$ for $1 \leq i \leq p-1$
has $p^{k-1}$ elements, so $|\Lambda_0(p^k)|=p^{k-1}|\Lambda_0(p)|$, and the claim follows.
\end{proof}

We do not know whether the hypothesis $t(p)=1$ can be dropped from Theorem \ref{bencon}. If there
were a Wall--Sun--Sun prime $p\equiv\pm1 \pmod 5$ with $\pi(p)\equiv 2 \pmod 4$, the
conclusion would fail for $p$, as follows. Suppose $p\equiv\pm1 \pmod 5$ has
$t(p)\ge 2$ and $\pi(p)\equiv 2\pmod 4$, and let $\alpha,\beta$ be the roots of
$x^2-x-1$ modulo $p$ with $\operatorname{ord}_p(\alpha)$ even and
$h=\operatorname{ord}_p(\beta)$ odd. Let $\alpha_2,\beta_2$ be their lifts to
$\mathbb{Z}_{p^2}$, so $\alpha_2\beta_2=-1$,
$\pi(p^2)=\pi(p)=2h$, and $\operatorname{ord}_{p^2}(\beta_2)=h$. Choose
$y=\beta_2+c$ with $p\mid c$ and $p^2\nmid c$. Then consider the Fibonacci sequence
\[
f_i\equiv \beta_2^{\,i}+\gamma(\alpha_2^{\,i}-\beta_2^{\,i})\pmod{p^2},
\]
where $\gamma=\frac{c}{\alpha_2-\beta_2}$.
If $f_i\equiv f_j\pmod{p^2}$, reduction modulo $p$ gives $j\equiv i\pmod h$,
so $j\equiv i$ or $i\pm h \pmod{2h}$. But $\alpha_2^h\equiv -1$ and
$\beta_2^h\equiv 1$ give
$f_i-f_{i+h}\equiv 2\gamma\alpha_2^{\,i}\not\equiv0\pmod{p^2}$. Hence
$f_0,\dots,f_{2h-1}$ are distinct, and the sequence is a maximal coprime
CF-sequence modulo $p^2$, while its reduction modulo $p$ is the geometric
sequence $\beta^i$ of length $h<\pi(p)$. No Wall--Sun--Sun prime is known, so
this scenario is hypothetical.


The next lemma relates CF-sequences modulo $m,n$ to those modulo $mn$.

\begin{lemma}\label{khubilai}
Let $m,n$ be relatively prime positive integers. Then
\begin{align}\label{ineqmu}
    \mu(mn) & \ \geq \ \mu(m) \mu(n);\\ \label{mu0}
    \mu_0(mn)& \ \geq \ \mu_0(m) \mu_0(n).
\end{align}
\end{lemma}

\begin{proof}
For an integer $x$, let $\Lambda(x)$ denote the set of integers $0\leq y<x$ such that the Fibonacci sequence $1,y,\dots$ is a coprime CF-sequence modulo $x$. One has $\mu(x) = |\Lambda(x)|$. We define a map
$$\theta: \Lambda(m) \ \times \ \Lambda (n) \ \rightarrow \ \Lambda (mn),$$
as follows. Given $a\in \Lambda(m)$ and $b\in \Lambda(n)$, by the Chinese Remainder Theorem, there exists a unique integer $c\in \{0,\ldots, mn-1\}$ such that $c\equiv a \pmod{m}$ and $c \equiv b \pmod{n}$. We claim that $c\in \Lambda(mn)$. Let $f_i, i\geq 0$ be the Fibonacci sequence with initial terms $f_0=1$ and $f_1=c$. Since the sequence $f_i,i\geq0$ reduces to $1,a,\dots$ modulo $m$, it is a coprime CF-sequence modulo $m$; similarly $\gcd(f_i,n)=1$ for all $i\geq 0$. Since $\gcd(m,n)=1$, it follows that $\gcd(f_i,mn)=1$. 

To see that $f_i,i\geq 0$, is a CF-sequence modulo $mn$, suppose that $f_i \equiv f_j \pmod{mn}$, and we prove that $f_{i+1} \equiv f_{j+1} \pmod{mn}$. It follows from $f_i \equiv f_j \pmod{mn}$ that $f_i \equiv f_j \pmod m$, and since $f_i,i\geq 0$ is a CF-sequence modulo $m$, we have $f_{i+1} \equiv f_{j+1} \pmod{m}$. Similarly, $f_{i+1} \equiv f_{j+1} \pmod{n}$. Again, since $\gcd(m,n)=1$, we conclude that $f_{i+1} \equiv f_{j+1} \pmod{mn}$. 

The map $\theta$ is injective, since $c$ is uniquely determined by $a,b$. Therefore, $|\Lambda(mn)| \geq |\Lambda(m)| \cdot |\Lambda(n)|$, and \eqref{ineqmu} follows. 

To prove \eqref{mu0}, it is sufficient to show that if $1,a,\dots$ is maximal modulo $m$ and $1,b,\dots$ is maximal modulo $n$, then $1,c,\dots$ is maximal modulo $mn$. This follows from the fact that the period of a Fibonacci sequence modulo $mn$ is the least common multiple of the periods modulo $m$ and $n$. In this case $\operatorname{lcm}(\pi(m),\pi(n))=\pi(mn)$, and so \eqref{mu0} follows from the injectivity of $\theta$. 
\end{proof}

We note that the map $\theta$ is not generally surjective. For example, with $m=5$ and $n=29$, one has $8\in \Lambda(5 \times 29)$, since $1, 8, 9,..., 139, 7$ is a coprime CF-sequence modulo $145=5 \times 29$. However, there are no values $(a,b) \in \Lambda(5) \times \Lambda(29)$ with $\theta(a,b)=8$, since the sequence reduced modulo $29$ is not cyclic. 

As another example, with $m=17$ and $n=19$, we have the maximal coprime CF-sequence $1,15,\dots$ modulo $17 \times 19$ while its reduction modulo $17$ is not a coprime CF-sequence.

The following theorem follows from Theorem \ref{ben2} and Lemma \ref{khubilai}. 

\begin{theorem}\label{nazlee1}
Let $n= p_{1}^{k_1}\cdots p_m^{k_m}$, where $p_1, \dots ,p_m$ are distinct primes with $p_i \equiv \pm 1 \pmod 5$ and $k_i\geq 1$ for all $1\leq i \leq m$. Then
\begin{align}\label{mu2}
\mu(n) & \ \geq \ \frac{2^sn}{p_1\cdots p_m} \geq 2^m,\\ \label{mu02}
\mu_0(n) & \ \geq \ \frac{n}{p_1\dots p_m},
\end{align}
where $s=\#\{1\leq i \leq m: k_i=1\}$.
\end{theorem}

\begin{proof}
By Lemma \ref{khubilai}, we have
$$\mu(n) \ \geq \ \mu(p_1^{k_1}) \cdots \mu(p_m^{k_m}).$$
By Theorem \ref{ben2}, we have $\mu(p_i^{k_i}) \geq \mu_0(p_i^{k_i}) \geq p_i^{k_i-1}\mu_0(p_i) \geq p_i^{k_i-1}$. The inequality in \eqref{mu2} then follows from this and $\mu(p_i) \geq 2$. The proof of \eqref{mu02} is similar. 
\end{proof}

\section{Integers with no Coprime CF-sequences}\label{nocoprime}

The next lemma gives examples of integers that do not admit coprime CF-sequences. 
\begin{lemma}
\label{viv}
    Let $n$ be an integer with a prime divisor $p$ such that $p=2$ or $p \equiv 3,7 \pmod{20}$ and $\pi(p)=2(p+1)$. Then $\mu(n) = 0$.
\end{lemma}
    
\begin{proof}
    If a prime $p$ satisfies the hypothesis of the lemma, then every Fibonacci sequence contains a multiple of $p$ \cite{alfred}. Therefore, if an integer $n$ has such a prime divisor $p$, every Fibonacci sequence contains a term that is not relatively prime with $n$, hence $\mu(n)=0$.
\end{proof}

The primes $p$ satisfying the hypothesis of Lemma \ref{viv} are primes that divide at least one term in every Fibonacci sequence. They are listed as \cite{oeis}
$$A000057:~2, 3, 7, 23, 43, 67, 83, 103, 127, 163, 167, 223, 227, 283, \dots.$$
It is not known if this sequence is infinite, but assuming the generalized Riemann hypothesis, the asymptotic density of these primes is positive \cite{Kumar2025,Sanna2024}. To be precise, let $\pi_{\mathbb P}(x)$ denote the number of primes less than or equal to $x$ (we avoid
$\pi(x)$, which denotes the Pisano period). A set of primes $P$ is said to have positive lower (relative) density if
\[
  \liminf_{x\to\infty}\frac{\pi_P(x)}{\pi_{\mathbb P}(x)}>0,
\]
where $\pi_P(x)=\#\{p\in P: p\le x\}$.

The natural density of a set $A$ of positive integers is defined as
 $$d(A)=\lim_{x \rightarrow \infty} \frac{ \# \{n\in A: n\leq x\}}{x},$$
where $\#X$ denotes the number of elements of $X$. 
\begin{lemma}
\label{viv density}
    Let $P$ be a set of primes such that $\sum_{p\in P}1/p=\infty$. Then the natural density
of integers $n$ with the property that $p\nmid n$ for all $p\in P$ is zero.
\end{lemma}

\begin{proof}
    Let $P=\{p_1,p_2,\dots\}$, where $p_1<p_2<\dots$, and let
    $$S(x) \ = \ \{ n \in \mathbb{N}: n \leq x~\mbox{and}~ p \nmid n \text{ for all } p \in P\}.$$ 
    We need to show that $\lim_{x \rightarrow \infty} \#S(x)/x = 0.$ 

For each $k\geq 1$, the proportion of integers modulo $p_1\cdots p_k$ that are relatively prime with $p_1,\ldots, p_k$ is given by 
$$\frac{\phi(p_1\cdots p_k)}{p_1\cdots p_k}=\prod_{i=1}^k \left ( 1- \frac{1}{p_i} \right).$$
    Let $x=p_1\cdots p_kM+y$, where $M\geq 0$ and $0\leq y<p_1\cdots p_k$. Then
    $$S(x) \subseteq S(p_1\cdots p_k M) \cup \left ( \mathbb{N} \cap (p_1\cdots p_kM,x] \right ).$$
    It follows that
    $$\#S(x) \leq \#S(p_1\cdots p_kM) + x-p_1\cdots p_kM \leq p_1\cdots p_kM \prod_{i=1}^k \left (1- \frac{1}{p_i} \right ) +p_1\cdots p_k,$$
    and so
    $$\frac{\#S(x)}{x} \leq \prod_{i=1}^k \left (1- \frac{1}{p_i} \right )+\frac{p_1\cdots p_k}{x}.$$
    It follows from this and the inequality $1-t\leq e^{-t}$ for all $t\geq 0$ that
    $$\limsup_{x \rightarrow \infty}\frac{\#S(x)}{x} \leq \prod_{i=1}^k \left (1- \frac{1}{p_i} \right ) \leq \prod_{i=1}^k \exp\left (-\frac{1}{p_i} \right ) \leq \exp \left (-\sum_{i=1}^k \frac{1}{p_i} \right ),$$
 for all $k\ge1$. Since $\sum_{i=1}^\infty 1/p_i=\infty$ by hypothesis, the right-hand side
tends to $0$ as $k\to\infty$. Hence $\limsup_{x\to\infty}\#S(x)/x=0$, and the lemma
follows.
\end{proof}

The hypothesis of Lemma \ref{viv density} holds whenever $P$ has positive lower density. Indeed,
choose $\delta$ with $0<\delta<\liminf_{x\to\infty}\pi_P(x)/\pi_{\mathbb P}(x)$. By the
prime number theorem, $\pi_{\mathbb P}(t)>t/(2\ln t)$ for all sufficiently large $t$, and
so $\pi_P(t)>\delta\,\pi_{\mathbb P}(t)>\delta t/(2\ln t)$ for all sufficiently large $t$.
By Abel's summation formula,
\begin{equation}\label{eq:abel}
  \sum_{\substack{p\in P\\ p\le x}}\frac1p=\frac{\pi_P(x)}{x}+\int_2^x\frac{\pi_P(t)}{t^2}\,dt
  \ \ge\ \int_2^x\frac{\pi_P(t)}{t^2}\,dt .
\end{equation}
For large $t$ the integrand exceeds $\delta/(2t\ln t)$, and $\int_2^\infty dt/(t\ln t)$
diverges. So the right-hand side of \eqref{eq:abel} tends to infinity, and
$\sum_{p\in P}1/p=\infty$.

\begin{theorem}\label{viv no sequence density}
Let $P$ be the set of primes in A000057, and assume that $\sum_{p\in P}1/p=\infty$ (by the remark after Lemma \ref{viv density}, this holds if $P$ has positive lower density, which is
known under GRH \cite{Kumar2025,Sanna2024}). Then
the natural density of the positive integers that admit a coprime CF-sequence is zero.
\end{theorem}

\begin{proof}
If $\mu(n)>0$, then by Lemma \ref{viv} no prime $p\in P$ divides $n$. Hence the set of such
$n$ is contained in the set of Lemma \ref{viv density}, which has natural density zero by that lemma.
A subset of a set of natural density zero has natural density zero.
\end{proof}

\section{CF-lengths Modulo Integers}\label{philength}

A coprime CF-length modulo $n$ is a number $k$ such that there exists a coprime CF-sequence of length $k$ modulo $n$. In this section, we investigate the possible lengths of CF-sequences. 

\begin{table}[ht]
\centering
\caption{Lengths of a coprime CF-sequence modulo $n<100$ }
\label{philengths}
\begin{tabular}{|l|l|}
\hline
Integer $n$ & coprime CF-length(s) \\
\hline
5 & 4 \\
11 & 5, 10 \\
19 & 9, 18\\
29 & 7, 14 \\
31 & 15, 30\\
41 & 40 \\
55 & 20 \\
59 & 29, 58\\
61 & 60 \\
71 & 35, 70 \\
79 & 39, 78 \\
89 & 44 \\
95 & 36 \\
\hline
\end{tabular}
\end{table}

The following lemma gives a complete description of odd-length coprime CF-sequences modulo integers. 

\begin{lemma}\label{odd}
     Suppose that $f_0,f_1,\dots$ is a coprime Fibonacci sequence of odd period modulo an integer $n$. Then every prime factor of $n$ satisfies $p \equiv \pm 1 \pmod{5}$ and $f_1/f_0$ is the unique root of $x^2-x-1=0$ modulo $n$ with $\operatorname{ord}_n(f_1/f_0)=\pi(n)/2$. In particular, every coprime Fibonacci sequence with odd period modulo an integer $n$ is a coprime CF-sequence modulo $n$ induced by a Fibonacci root modulo $n$ and is unique up to multiplication. 
\end{lemma} 

\begin{proof}
We first note that $5 \nmid n$, since every coprime Fibonacci sequence modulo 5 has even least period. Similarly $2 \nmid n$, since every Fibonacci sequence contains an even number, hence it would not be a coprime sequence modulo $n$ if $n$ is even. Let $d$ be the least period of a coprime Fibonacci sequence $f_i, i\geq 0$, modulo $n$. Then by \eqref{fibeq}, we have
    \begin{equation}\label{condcyc}
    \begin{cases} 
F_df_1+(F_{d-1}-1)f_0  \ \equiv \ 0 \pmod{n};& \\
(F_{d+1}-1)f_1+F_{d}f_0 \ \equiv \ 0 \pmod{n}. & 
\end{cases}
\end{equation}
From this system of equations, we have
$$F_d^2 \ \equiv \ (F_{d-1}-1)(F_{d+1}-1) \ \equiv \ F_{d-1}F_{d+1}-F_{d-1}-F_{d+1}+1 \pmod{n},$$
and so 
\begin{equation}\label{fd}
    F_{d-1}+F_{d+1} \ \equiv \ F_{d-1}F_{d+1}-F_d^2+1 \ \equiv \ (-1)^d+1 \ \equiv \ 0 \pmod{n}.
    \end{equation}
Let $y=F_{d-1}$, and so $F_{d+1} \equiv -y \pmod{n}$ and $F_d=F_{d+1}-F_{d-1} \equiv -2y \pmod{n}$. From the identity $F_{d-1}F_{d+1}=F_d^2+(-1)^d$, we conclude that $-y^2 \equiv (-2y)^2-1 \pmod{n}$, or equivalently, $5y^2 \equiv 1 \pmod n$, hence $5$ is a quadratic residue modulo $n$. It follows that $5$ is a quadratic residue modulo every prime factor $p$ of $n$, or equivalently, $p \equiv \pm 1 \pmod{5}$. 

It follows from \eqref{condcyc} that $-2yf_1+(y-1)f_0 \equiv 0 \pmod{n}$, and so $f_1/f_0 \equiv (y-1)/(2y) \pmod{n}$. A simple algebraic calculation shows that $5y^2 \equiv 1 \pmod{n}$ implies $(y-1)/(2y)$ is a root of $x^2-x-1$ modulo $n$, hence $f_1/f_0$ is a root of $x^2-x-1$ modulo every prime power factor $p^m$ of $n$. Since the least period of $f_i,i\geq 0$, modulo $n$ is odd, $\operatorname{ord}_{p^m}(f_1/f_0)$ is odd, and by Lemma \ref{ordalpha}, it equals $\pi(p^m)/2$. Therefore, if $n=p_1^{m_1}\cdots p_k^{m_k}$ is the prime factorization of $n$, we have
\begin{align}
\nonumber
\operatorname{ord}_n(f_1/f_0) & \ = \ \operatorname{lcm}(\operatorname{ord}_{p_1^{m_1}}(f_1/f_0),\ldots, \operatorname{ord}_{p_k^{m_k}}(f_1/f_0)) \\
\nonumber
& \ =\ \operatorname{lcm} (\pi(p_1^{m_1})/2,\ldots, \pi(p_k^{m_k})/2)\\
\nonumber
& \ = \ \frac{1}{2}\operatorname{lcm}(\pi(p_1^{m_1}),\ldots, \pi(p_k^{m_k})) \\
& \ = \ \frac{1}{2}\pi(n).
\end{align}
It follows that the only coprime Fibonacci sequence modulo $n$ with odd period is equivalent to the geometric sequence $1,x,x^2,\dots$ where $x^2-x-1 \equiv 0 \pmod{n}$ with length $\operatorname{ord}_n(x)=\pi(n)/2$. Note that such $x$ modulo $n$ is unique if it exists, since $x \pmod{p_i^{m_i}}$ is unique for each $1\leq i \leq k$.
\end{proof}

The uniqueness property in Lemma \ref{odd} does not hold for coprime Fibonacci sequences with even period. For example, there are 112 non-equivalent coprime CF-sequences modulo 199: 111 of them have length 22,
and the remaining one, of length 11, is the geometric sequence of the Fibonacci root of
odd order, as predicted by Lemma \ref{odd}. Lemma \ref{odd} fails for even-length Fibonacci sequences in one additional way: not every coprime Fibonacci sequence with even least period is necessarily a CF-sequence. For example, modulo $13$ the Fibonacci sequence $1,7,\dots$ is a coprime Fibonacci sequence of least period 28; since there are only 12 nonzero
residues modulo 13, it is not a CF-sequence.

\begin{lemma}\label{even}
     Let $n=p_1^{m_1}\cdots p_k^{m_k}$, where $p_i\neq 5$ are distinct primes and $m_i\geq 1$ for all $1\leq i \leq k$. If $f_0,f_1,\dots$ is a coprime Fibonacci sequence modulo $n$ of even length $d$, then $d=\pi(n)$. 
\end{lemma} 

\begin{proof}
    Equation \eqref{fd} turns into $F_{d-1}+F_{d+1} \equiv 2 \pmod{n}$. Letting $y=F_{d-1}$, we have $F_{d+1} \equiv 2-y \pmod{n}$ and $F_d \equiv 2-2y \pmod{n}$. 

    By reduction modulo $p_i^{m_i}$, we conclude from \eqref{condcyc} that $(2-2y)f_1+(y-1)f_0 \equiv 0 \pmod{n}$ and $(1-y)f_1+(2-2y)f_0 \equiv 0 \pmod{n}$, and so 
    \begin{align}\label{lucaseq1}
        (f_0-2f_1)(y-1) & \ \equiv \ 0 \pmod{p_i^{m_i}},\\ \label{lucaseq2}
        (2f_0+f_1)(y-1) & \ \equiv \ 0 \pmod{p_i^{m_i}}.
    \end{align} 
    Since $p_i \neq 5$, either $p_i \nmid (f_0-2f_1)$ or $p_i \nmid (2f_0+f_1)$, and so $y \equiv 1 \pmod{p_i^{m_i}}$, which in turn implies that $F_d \equiv 0 \pmod{p_i^{m_i}}$ and $F_{d+1} \equiv 1 \pmod{p_i^{m_i}}$ for all $1\leq i \leq k$. Therefore, $F_d \equiv 0 \pmod{n}$ and $F_{d+1} \equiv 1 \pmod{n}$, and so $\pi(n) \mid d$. Since $d \mid \pi(n)$ also, we conclude that $d=\pi(n)$.
\end{proof}

Lemma \ref{even} fails if $5 \mid n$. For example, for $n=145$, the coprime Fibonacci sequence $1,8, \dots$ has length $28 \neq 140 = \pi(145) = \lcm(\pi(5), \pi(29)) = \lcm(20, 14)$.

\begin{lemma}\label{5t}
Let $s\geq 1$. If $i \equiv 0 \pmod{4\times 5^{s-1}}$, then $F_i+2F_{i-1} \equiv 2 \pmod{5^s}$. 
\end{lemma}

\begin{proof}
Write $i=4\cdot5^{s-1}r$; then $i = 2k$ with $k=2\cdot5^{s-1}r$, which is even. Using $F_i+2F_{i-1}=L_i$ and the
identity $L_{2k}=5F_k^2+2(-1)^k$, we get
\[
  F_i+2F_{i-1}-2 \;=\; L_{2k}-2 \;=\; 5F_k^2 .
\]
Since $5F_n \mid F_{5n}$ for all $n$, induction gives $5^{j}\mid F_{5^j m}$; hence
$5^{s-1}\mid F_k$ and $5^s\mid 5F_k^2$.
\end{proof}

\begin{lemma}\label{5div}
Let $n=5^s m$, where $s\ge 1$ and $5\nmid m$. Then every coprime Fibonacci sequence
modulo $n$ has least period
\[
  d=\operatorname{lcm}\bigl(4\cdot 5^{s-1},\,\pi(m)\bigr).
\]
Consequently $d=\pi(n)$ if $5^s\mid\pi(m)$, and $d=\pi(n)/5$ if $5^s\nmid\pi(m)$.
\end{lemma}

\begin{proof}
Let $f_0,f_1,\dots$ be a coprime Fibonacci sequence modulo $n$. Modulo $5$ the coprime
Fibonacci sequences are the nonzero multiples of $1,3,4,2,\dots$, so $f_1\equiv 3f_0$,
i.e.\ $5\mid 2f_1-f_0$, and the least period modulo $5$ is $4$. The same holds for every
shifted sequence $f_j,f_{j+1},\dots$.

First, we show that the least period modulo $5^s$ is $4\cdot5^{s-1}$. Let $e=4\cdot 5^{s-1}$. By \eqref{fibeq}, $f_e-f_0=F_ef_1+(F_{e-1}-1)f_0$, and by Lemma \ref{5t},
$2(F_{e-1}-1)\equiv -F_e \pmod{5^s}$. Hence
$2(f_e-f_0)\equiv F_e(2f_1-f_0)\pmod{5^s}$. This is $\equiv 0\pmod{5^s}$, because
$\nu_5(F_e)=\nu_5(e)=s-1$ and $5\mid 2f_1-f_0$. Applying this to the shifted sequence gives
$f_{e+1}\equiv f_1$, so $e$ is a period modulo $5^s$. If $s=1$ we are done. If $s\ge2$, the
least period is a multiple of $4$ dividing $e$, so it suffices to show that
$e'=4\cdot 5^{s-2}$ is not a period. Write $F_{e'}=5^{s-2}u$ and $F_{e'/2}=5^{s-2}w$ with
$5\nmid u$. Using $F_{e'\pm1}=(L_{e'}\pm F_{e'})/2$ and $L_{e'}-2=5F_{e'/2}^2$, the two
conditions $f_{e'}\equiv f_0$ and $f_{e'+1}\equiv f_1 \pmod{5^s}$ become, after dividing
by $5^{s-2}/2$,
\[
  u(2f_1-f_0)+c f_0\equiv 0, \qquad u(f_1+2f_0)+c f_1\equiv 0 \pmod{25},
  \qquad c=5^{s-1}w^2 .
\]
Subtracting the first congruence from twice the second gives
$5uf_0 + c(2f_1-f_0)\equiv 0 \pmod{25}$. Here $5\mid c$ and $5\mid 2f_1-f_0$, so
$25\mid 5uf_0$, which contradicts $5\nmid uf_0$.

Second, we show that $\pi(m)\mid d$. By Lemma \ref{odd}, $d$ is even, so \eqref{fd} gives
$F_{d-1}+F_{d+1}\equiv 2\pmod n$. Exactly as in the proof of Lemma \ref{even}, \eqref{lucaseq1} and \eqref{lucaseq2}
give $y=F_{d-1}\equiv 1 \pmod{p_i^{m_i}}$ for every prime power $p_i^{m_i}\,\|\, m$. Hence
$F_d\equiv 0$ and $F_{d+1}\equiv 1 \pmod m$, i.e.\ $\pi(m)\mid d$.

Finally, by the Chinese Remainder Theorem, $d$ is the least common multiple of the
least periods modulo $5^s$ and modulo $m$. The latter divides $\pi(m)$, and $\pi(m)\mid d$ by the previous paragraph; together with the fact that the least period modulo $5^s$ is $4 \cdot 5^{s-1}$, this gives $d=\operatorname{lcm}(4\cdot5^{s-1},\pi(m))$.
Finally $\pi(n)=\operatorname{lcm}(\pi(5^s),\pi(m))=\operatorname{lcm}(4\cdot5^{s},\pi(m))$.
This equals $d$ if $\nu_5(\pi(m))\ge s$, and equals $5d$ otherwise.
\end{proof}

The following theorem follows from Lemmas \ref{odd}, \ref{even}, and \ref{5div}.

\begin{theorem}\label{mainlengths}
    Let $n=5^s m$ be a positive integer, where $s\geq 0$ and $5 \nmid m$. Let $d$ be the length of a coprime Fibonacci sequence $f_0,f_1,\dots$ modulo $n$.  
    \begin{itemize}
        \item[i)] If $d$ is odd, then $d=\pi(n)/2$, every prime factor of $n$ equals $\pm 1 \pmod{5}$, and the sequence is equivalent to the geometric sequence $1,x,x^2,\dots$ where $x$ is the only root of $x^2-x-1$ modulo $n$ with odd multiplicative order modulo $n$. 
        \item[ii)] If $d$ is even and $5^s \mid \pi(m)$, then $d=\pi(n)$. 
        \item[iii)] If $d$ is even and $5^s \nmid \pi(m)$, then $d=\pi(n)/5$. 
        \end{itemize}
        In particular, there exist at most two possible lengths for coprime CF-sequences modulo $n$, and if there are two lengths, one is twice the other.
\end{theorem}

\begin{corollary}
Let $p \neq 2, 5$ be a prime number.  
\begin{itemize}
\item[i)] If $p \equiv \pm 1 \pmod{5}$ and $\pi(p) \equiv 0 \pmod 4$, then every coprime CF-sequence modulo $p$ is maximal; i.e., $\mu_0(p)=\mu(p)$. 
\item[ii)] If $p \equiv \pm 1 \pmod{5}$ and $\pi(p) \equiv 2 \pmod 4$, then every coprime CF-sequence modulo $p$ is maximal except one; i.e., $\mu_0(p)=\mu(p)-1$.
\item[iii)] If $p \equiv \pm 2 \pmod{5}$, then every coprime CF-sequence modulo $p$ is maximal; i.e., $\mu_0(p)=\mu(p)$.  
\end{itemize}
\end{corollary}

\begin{proof}
By Theorem \ref{mainlengths} the only possible length of a non-maximal coprime CF-sequence modulo $p$ is
$\pi(p)/2$, which is odd. By Lemma \ref{odd} this occurs if and only if some Fibonacci root
modulo $p$ has odd order, i.e.\ (Lemma \ref{ordalpha}) $p\equiv\pm1\pmod 5$ and
$\pi(p)\equiv2\pmod4$, and then it occurs for exactly one equivalence class.
\end{proof}

\section{CF-sequences in Finite Groups}\label{groups}

\begin{example}
    Let $G = \mathbb{Z}_7\times\mathbb{Z}_7$. 
    Let $g_0 = (1,1)$ and $g_1 = (2,3)$. Then \[(1,1), (2,3), (3,4), (5,0), \dots, (0,6), (1,2), (1,1), (2,3) \dots\] is a cyclic Fibonacci sequence in $G$. More generally, every group of the form $G=\mathbb Z_n\times\mathbb Z_n$, $n\ge 2$, admits a non-constant CF-sequence, since the Fibonacci sequence in $G$ starting with $g_0=(0,1)$ and $g_1=(1,0)$ is always cyclic.
\end{example}

\begin{theorem}\label{allabel}
    Every finite non-cyclic abelian group admits a non-constant CF-sequence.
\end{theorem}

\begin{proof}
Let $G \cong \mathbb{Z}_{n_1} \times \cdots \times \mathbb{Z}_{n_k}$ be the invariant factor decomposition of group $G$, where $n_i \mid n_{i+1}$ for $1\leq i \leq k-1$. In particular, $\mathbb{Z}_{n_1} \times \mathbb{Z}_{n_1}$ is a subgroup of $G$, hence it is sufficient to prove the claim in the case $G=\mathbb{Z}_n\times\mathbb{Z}_n$. 

Let $g_0,g_1,\dots$ be the Fibonacci sequence in $G$ with initial terms $g_0=(0,1)$ and $g_1=(1,0)$. We need to show that if $g_i=g_j$, then $g_{i+1}=g_{j+1}$. By induction on $k\geq 0$, one  has
    \begin{align*}
        &g_k \ = \ (F_k,F_{k-1}),~k\geq 0
    \end{align*}
    (recall $F_{-1} = 1$).
    Now, if $g_i=g_j$ for some $i,j\geq 0$, then 
    \begin{align*}
        &(F_i,F_{i-1}) \ = \ (F_{j},F_{j-1}), 
    \end{align*}
    and so $F_i\equiv  F_j \pmod{n}$ and $F_{i-1}\equiv F_{j-1}  \pmod{n}$. It follows that $F_{i+1} \equiv F_{j+1} \pmod{n}$ (and also $\pi(n) \mid (i-j)$), hence $g_{i+1}=g_{j+1}$. We conclude that $g_0,g_1,\dots$ is a cyclic Fibonacci sequence with period $\pi(n)$. 
\end{proof}

\begin{example}\label{reduced CF in groups}
    Both  $\mathbb{Z}_2 \times \mathbb{Z}_2$ and $\mathbb{Z}_3 \times \mathbb{Z}_3$ admit reduced CF-sequences: 
    \begin{align*}
        \mathbb{Z}_2 \times  \mathbb{Z}_2: & (0,1),(1,0),(1,1), \dots; \\
      \mathbb{Z}_3 \times  \mathbb{Z}_3: &   (0,1),(1,0),(1,1),(2,1),(0,2),(2,0),(2,2),(1,2), \dots .
    \end{align*}
\end{example}

Let $G$ be a group that admits a reduced Fibonacci sequence and let $N$ be a proper non-trivial normal subgroup of $G$. The projection $G \mapsto G/N$ maps a reduced Fibonacci sequence to a complete Fibonacci sequence, a sequence that includes every element of $G/N$ (the coset $N$ is hit because $N$ contains a non-identity element, and every other coset $gN$ contains $g \ne e$). It follows from Theorem \ref{knoxburr} that $G/N$ is a cyclic group of order $n=5^km$, where $k\geq 0$ and $m\in \{1,2,4,6,7,14\} \cup \{3^j:j\geq 0\}$.

\begin{theorem}\label{khubilai2}
    The only finite non-cyclic abelian groups that admit reduced Fibonacci sequences are $\mathbb{Z}_2 \times \mathbb{Z}_2$ and $\mathbb{Z}_3 \times \mathbb{Z}_3$.
\end{theorem}

\begin{proof}
Let $G\cong\mathbb Z_{n_1}\times\cdots\times\mathbb Z_{n_k}$, with $k\ge2$, $1<n_1$ and
$n_i\mid n_{i+1}$, be a non-cyclic abelian group admitting a reduced Fibonacci sequence. By the
discussion above, $G/N$ is cyclic for every proper non-trivial subgroup $N$. Let $p$ be a
prime dividing $n_1$.
If $k\ge3$, then $G/\mathbb Z_{n_k}\cong\mathbb Z_{n_1}\times\cdots\times\mathbb Z_{n_{k-1}}$
is not cyclic, so $k=2$. Let $N_p$ be the subgroup of order $p$ of $\mathbb Z_{n_2}$; then
$G/N_p\cong\mathbb Z_{n_1}\times\mathbb Z_{n_2/p}$ is cyclic only if
$\gcd(n_1,n_2/p)=1$. Since $n_1\mid n_2$, this forces $n_1=p$ and $p^2\nmid n_2$. If a prime
$q\ne p$ divided $n_2$, then the quotient $\mathbb Z_p\times\mathbb Z_{n_2/q}$ by the
subgroup of order $q$ would not be cyclic. Hence $n_2=p$ and $G\cong\mathbb Z_p\times\mathbb Z_p$.
The quotient $\mathbb Z_p$ admits a complete Fibonacci sequence, so $p\in\{2,3,5,7\}$ by
Theorem \ref{knoxburr}. Finally, every Fibonacci sequence in $\mathbb Z_p\times\mathbb Z_p$ has least
period dividing $\pi(p)$, and $\pi(5)=20<24=5^2-1$ and $\pi(7)=16<48=7^2-1$. So
$\mathbb Z_5^2$ and $\mathbb Z_7^2$ admit no reduced sequence, while Example \ref{reduced CF in groups} handles
$p=2,3$.
\end{proof}

Next, we discuss CF-sequences in semidirect products of cyclic groups. 

\begin{definition} 
Let $m,n,a$ be positive integers such that $a^n \equiv 1 \pmod{m}$. The semidirect product $\mathbb{Z}_m \rtimes \mathbb{Z}_n$ is defined by 
$$(x_1, y_1)*(x_2, y_2) \ = \ (x_1 + a^{y_1}x_2, y_1 + y_2).$$  
\end{definition}

\begin{example}
    The following is a reduced (but not cyclic) Fibonacci sequence in $\mathbb{Z}_3 \rtimes \mathbb{Z}_2$ (with $a=2$): 
    $$(0,1), (1,0), (2,1), (0,1), (2,0), (1,1),\dots .$$
    We conjecture that there are no reduced Fibonacci sequences in a non-abelian group of order $>6$. This conjecture is supported by data from Table \ref{nonabelian-search}.
\end{example}

\begin{table}[htbp]
\centering
\caption{Coverage and cyclic Fibonacci sequences in small non-abelian groups.
Coverage is the number of distinct elements visited over one period of a
Fibonacci sequence, maximized over all starting pairs $(g_0,g_1) \in G
\times G$ (exhaustive search); it need not come from a cyclic sequence.
``Reduced?'' asks whether some sequence (cyclic or not) attains coverage
$|G|-1$ while omitting the identity. ``CF lengths'' lists the periods of
the \emph{cyclic} Fibonacci sequences in $G$, excluding the trivial
constant sequence at the identity (length 1).}
\label{nonabelian-search}
\begin{tabular}{lccccc}
\toprule
Group & $|G|$ & Max coverage & Reduced? & CF-sequence? & CF lengths \\
\midrule
$S_3 \cong D_3$        & 6  & $5/6$   & Yes & No  & --      \\
$D_4$                  & 8  & $5/8$   & No  & Yes & $3$     \\
$Q_8$ (Dic$_2$)        & 8  & $4/8$   & No  & Yes & $3$     \\
$D_5$                  & 10 & $5/10$  & No  & Yes & $4$     \\
$D_6$                  & 12 & $6/12$  & No  & Yes & $3$     \\
Dic$_3$ ($Q_{12}$)     & 12 & $6/12$  & No  & No  & --      \\
$A_4$                  & 12 & $10/12$ & No  & Yes & $3$     \\
$D_7$                  & 14 & $7/14$  & No  & No  & --      \\
$D_8$                  & 16 & $6/16$  & No  & Yes & $3$     \\
$Q_{16}$ (Dic$_4$)     & 16 & $6/16$  & No  & Yes & $3$     \\
$D_9$                  & 18 & $9/18$  & No  & No  & --      \\
$D_{10}$               & 20 & $10/20$ & No  & Yes & $3,4$   \\
$Q_{20}$ (Dic$_5$)     & 20 & $10/20$ & No  & Yes & $4$     \\
$\mathbb{Z}_7 \rtimes \mathbb{Z}_3$ & 21 & $16/21$ & No & No & -- \\
$S_4$                  & 24 & $13/24$ & No  & Yes & $3$     \\
\bottomrule
\end{tabular}
\end{table}

\begin{example}
Let $p$ be a prime with $p\equiv1\pmod5$, and let $t\in\mathbb Z_p^\times$ have multiplicative order $5$. The Fibonacci sequence in $G=\mathbb Z_p\rtimes\mathbb Z_5$ (with $a=t$ in Definition~5.5) with $f_0=(0,1)$ and $f_1=(1,3)$ is a CF-sequence of length $4p$ in $G$. Explicitly, the product in $G$ is
\[
  (x_1,y_1)*(x_2,y_2)=(x_1+t^{y_1}x_2,\ y_1+y_2),
\]
which is well defined because $t^5\equiv1\pmod p$.
Since $t\not\equiv1$ and $t^5\equiv1\pmod p$, we have $1+t+t^2+t^3+t^4\equiv0\pmod p$.
Using the recursion $f_{i+1}=f_{i-1}*f_i$ and this relation, a straightforward induction
on $r\ge0$ shows that
$$f_{4r+j} \ = \ \begin{cases}
\left (-rt^2-r , 1 \right ) & \text{ if } j=0;\\
(-rt^2+1,3) & \text{ if } j=1;\\
(rt^4+(r+1)t,4) & \text{ if } j=2;\\
((r+1)t^4+1,2) & \text{ if } j=3.
\end{cases}$$

To prove cyclicity, suppose $f_i=f_j$. The second coordinates of $f_{4r},f_{4r+1},
f_{4r+2},f_{4r+3}$ are $1,3,4,2$, which are distinct, so $i\equiv j\pmod 4$. First,
suppose that $i=4r$ for some integer $r$, hence $j=4r'$ for some integer $r'$. It follows that $f_{4r}=f_{4r'}$, we must have $-rt^2-r=-r't^2-r' \pmod{p}$, which is possible only if $r \equiv r' \pmod p$. Similarly this applies for other indices (this uses $t^2 + 1, t^2, t^4 + t, t^4 \not\equiv 0 \pmod{p}$, which hold because $t$ has order $5$). It follows that $f_0,f_1,\ldots$, is a coprime CF-sequence of length $4p$ in $G$. It is coprime, since every proper subgroup of $G$ contains less than $4p$ elements. 
\end{example}

Next, we discuss coprime CF-sequences in abelian groups.

\begin{example}
    Let $G \cong \mathbb{Z}_{2^k} \times \mathbb{Z}_{7 \times 2^k}$, $k\geq 5$. Then the Fibonacci sequence $g_i,i\geq 0$, with starting terms $g_0=(0,1)$ and $g_1=(1,1)$ is a coprime CF-sequence in $G$. More generally, if $m \mid n$ and $\pi(m)=\pi(n)$, then the Fibonacci sequence with starting terms $(0,1),(1,1)$ is a coprime CF-sequence in $\mathbb{Z}_m \times \mathbb{Z}_n$. In this case $\pi(7)=16$, and so for $k\geq 5$: $$\pi(7\times 2^k)=\operatorname{lcm}(\pi(7), \pi(2^k))=\operatorname{lcm}(16, 3 \times 2^{k-1})=3 \times 2^{k-1}=\pi(2^k).$$
\end{example}

\begin{example}\label{2k}
 Let $G \cong \mathbb{Z}_2 \times \mathbb{Z}_{2^k}$, $k\geq 2$. Then there are no coprime CF-sequences in $G$. 

Proof: On the contrary, suppose $g_0,g_1,\dots$ is a coprime CF-sequence in $G$. If all first coordinates vanish, the sequence lies in the proper subgroup $0\times\mathbb Z_{2^k}$. Otherwise the first coordinates form the sequence $0,1,1,\dots$
modulo $2$ up to a shift, so after shifting we may assume $g_0=(0,\alpha)$ and $g_1=(1,\beta)$.
Here ``coprime'' is meant in the sense of Definition~1.4(ii). Since $g_0,g_1,\dots$ is a coprime CF-sequence, at least one of $\alpha$ or $\beta$ is odd, otherwise the sequence is contained in the subgroup $\mathbb{Z}_2 \times \mathbb{Z}_{2^{k-1}}$. Then $$g_i=(F_i,\beta F_i+\alpha F_{i-1}).$$

For $k\ge3$, we have $$Q^{3\cdot2^{k-2}}\equiv(1+2^{k-1})I \pmod{2^k},$$ where
$Q=\left(\begin{smallmatrix}1&1\\1&0\end{smallmatrix}\right)$. For $k=3$, this holds because
$$Q^6=\left(\begin{smallmatrix}13&8\\8&5\end{smallmatrix}\right)\equiv5I\pmod8.$$ If
$Q^{3\cdot2^{k-2}}=(1+2^{k-1})I+2^kA$, then squaring gives
$$Q^{3\cdot 2^{k-1}}\equiv(1+2^k+2^{2k-2})I\equiv(1+2^k)I\pmod{2^{k+1}},$$ since
$2k-2\ge k+1$. Hence $F_{i+3\cdot2^{k-2}}\equiv(1+2^{k-1})F_i \pmod{2^k}$ for all $i$.
Since $F_i$ is even exactly when $3\mid i$, we get, for $i\equiv0\pmod 3$ and $k\ge3$
\cite{Jacobson},
 \begin{align}
     F_{i+3 \times 2^{k-2}} & \equiv F_i \pmod{2^k};\\
     F_{i\pm 1+3 \times 2^{k-2}} & \equiv F_{i \pm 1}+2^{k-1} \pmod{2^k}.
 \end{align}
Put $N=3\cdot2^{k-2}$. Since $g_{i+1}=g_{i-1}+g_i$, the differences $d_i=g_{i+N}-g_i$
also satisfy $d_{i+1}=d_{i-1}+d_i$. By (5.1) and (5.2):
\begin{itemize}
\item if $\alpha$ is even and $\beta$ is odd, then $g_N=g_0$ but $g_{1+N}\ne g_1$;
\item if $\alpha$ is odd and $\beta$ is even, then $g_{1+N}=g_1$ but $g_{2+N}\ne g_2$,
  because $d_2=d_0+d_1=d_0\ne0$;
\item if $\alpha$ and $\beta$ are both odd, then $g_{2+N}=g_2$ but $g_{3+N}\ne g_3$,
  because $d_3=d_1+d_2=d_1\ne0$.
\end{itemize}
In each case $g_i=g_{i+N}$ but $g_{i+1}\ne g_{i+1+N}$ for some $i$, so the sequence is not
cyclic, and the claim follows.

For $k=2$, write $g_i=(a_i,h_i)$. Every Fibonacci sequence satisfies
$h_{i+3}=h_i+2h_{i+1}$, and $(a_i)$ has period $3$, so $g_{i+3}=g_i$ if and only if
$h_{i+1}$ is even. Modulo $2$, $(h_i)$ is a non-zero Fibonacci sequence (otherwise the
sequence lies in $\mathbb Z_2\times2\mathbb Z_4$), hence a shift of $0,1,1,\dots$. Choose
$i$ with $h_{i+1}$ even. Then $h_{i+2}$ is odd, so $g_{i+3}=g_i$ but
$g_{i+4}\neq g_{i+1}$, and the sequence is not cyclic.
\end{example}

\section{Some Open Problems}\label{openproblems}

Not every coprime CF-sequence is induced by a Fibonacci root. As shown in Table \ref{philengths1}, there are primes (including primes with $p \equiv \pm 2 \pmod{5}$) that admit noticeably more non-equivalent coprime CF-sequences than the at most two induced by the Fibonacci roots. This raises the following open questions: Are there infinitely many primes $p$ for which $\mu(p)>2$? More generally, is $\limsup_{p \rightarrow \infty} \mu(p)=\infty$? 
\begin{table}[ht]
\centering
\caption{Primes $<1000$ with more than two non-equivalent coprime CF-sequences, i.e., $\mu(p) > 2$ }
\label{philengths1}
\begin{tabular}{|l|llllllllll|}
\hline
$p$ & 199 & 211 & 233 & 281 & 421 & 461 & 521 & 557 & 859 & 911 \\
\hline
$\mu(p)$ & 112 & 44 & 104 & 86 & 170 & 140 & 392 & 186 & 236 & 352 \\
\hline
\end{tabular}
\end{table}

A prime $p \equiv \pm 2 \pmod{5}$, for which Fibonacci roots modulo $p$ do not exist, can nevertheless admit a coprime CF-sequence. For example, modulo $233$, the sequence  
$$1, 7, 8, 15, 23, 38, 61, 99, 160, \ldots, 70, 190, 27, 217, 11, 228, 6,$$
is a coprime CF-sequence. Table \ref{philengths2} lists the first few primes $p \equiv \pm 2\pmod{5}$ that admit a coprime CF-sequence $f_0=1,f_1,\dots$ together with one corresponding choice of $f_1$. This leads to the following open question: Are there infinitely many primes $p \equiv \pm 2 \pmod{5}$ for which $\mu(p)>0$? 

\begin{table}[ht]
\centering
\caption{The first nine primes $\equiv \pm 2 \pmod{5}$ with coprime CF-sequences}
\label{philengths2}
\begin{tabular}{|l|lllllllll|}
\hline
$p$ & 233 & 557 & 1087 & 1103 & 1427 & 1597 & 2207 & 2417 & 3167 \\ \hline
$f_1$ & 7 & 9 & 12 & 9 & 11 & 7 & 7 & 7 & 7 \\
\hline
\end{tabular}
\end{table}

There remain many open questions concerning Fibonacci sequences in finite groups. We conclude by highlighting a few of them:
\begin{itemize}
    \item Let $\lambda(G)$ denote the maximum possible length of a Fibonacci sequence in a non-cyclic finite group $G$. What is $\limsup \lambda(G)/|G|$ as $|G|\to\infty$?
    \item Which finite abelian groups admit a coprime CF-sequence?
    \item Which finite groups admit a reduced Fibonacci sequence? 
\end{itemize}

\section*{Acknowledgements}
This research was conducted during the Summer 2026 Polymath Jr. workshop. The authors are thankful to the NSF for its support through the Grant DMS2341670. An AI assistant (Aristotle) was used to check and revise this manuscript, including correcting numerical errors, supplying missing hypotheses, and modifying several proofs in a minor way. The AI assistant was also sued to cross-verify the proofs in the revised paper, obtaining complete Lean certificates for all of them. The authors verified all such content and take full responsibility for it.

\section*{Disclosure statement}
No conflict of interest has been reported by the authors.

\end{document}